\documentclass{amsart}

\usepackage{amsmath, amssymb, amsthm, mathtools}
\usepackage{mleftright}
\usepackage{enumitem}

\usepackage[a4paper,margin=2cm]{geometry}

\usepackage{tikz}
\usepackage{tikz-cd}

\usepackage{hyperref}

\hypersetup{
    colorlinks=true,           % make the links colored
    linkcolor=blue,            % color TOC links in blue
    urlcolor=red,              % color URLs in red
    citecolor=[rgb]{0,0.7,0},
    linktoc=all                % 'all'= create links for everything in the TOC
}

\newtheorem{theorem}{Theorem}[section]

\newtheorem{proposition}[theorem]{Proposition}
\newtheorem{lemma}[theorem]{Lemma}
\newtheorem{corollary}[theorem]{Corollary}

\theoremstyle{definition}
\newtheorem{definition}[theorem]{Definition}
\newtheorem{conjecture}[theorem]{Conjecture}

\newtheorem{remark}[theorem]{Remark}
\newtheorem{example}[theorem]{Example}

\newcommand{\Am}{\mathcal{A}}
\newcommand{\Bm}{\mathcal{B}}

\newcommand{\TT}{\mathbb{T}}
\newcommand{\ZZ}{\mathbb{Z}}

\newcommand{\QQ}{\mathbb{Q}}
\newcommand{\RR}{\mathbb{R}}
\newcommand{\CC}{\mathbb{C}}

\newcommand{\al}{\alpha}

\newcommand{\G}{\Gamma}

\newcommand{\age}{\operatorname{age}}
\newcommand{\codeg}{\operatorname{codeg}}
\newcommand{\conv}{\operatorname{conv}}

\newcommand{\Hom}{\operatorname{Hom}}

\newcommand{\rank}{\operatorname{rank}}
\newcommand{\relint}{\operatorname{relint}}

\newcommand{\fractional}[1]{{\mleft\{ {#1} \mright\}}}
\newcommand{\dif}{\mathrm{d}}

\DeclareMathOperator{\coker}{coker}

\DeclareMathOperator{\DG}{DG}
\DeclareMathOperator{\id}{id}
\DeclareMathOperator{\sat}{sat}
\usepackage{graphicx}

\title{A Proof of the Cayley Lattice Polytope Conjecture}

\author[J.~Hofscheier]{Johannes Hofscheier}
\author[V.~Kurylenko]{Vadym Kurylenko}

\address[J.~Hofscheier]{School of Mathematical Sciences\\University of Nottingham\\ Nottingham\\NG7 2RD\\UK}
\email{johannes.hofscheier@nottingham.ac.uk}

\address[V.~Kurylenko]{Faculty of Mathematics, Otto-von-Guericke-Universit\"at Magdeburg, Universit\"atsplatz 2, 39106 Magdeburg, Germany.}
\email{vadym.kurylenko@ovgu.de}


\begin{document}

\begin{abstract}
	We prove the Cayley Lattice Polytope Conjecture first predicted by Batyrev and Nill in 2006.
	That is, we show that a lattice polytope \(P\) with \(\dim(P) > 2 \deg(P)\) is a Cayley polytope.
	Our approach relies on establishing a bijective correspondence between lattice polytopes and certain locally compact abelian groups which allows us to make use of methods from harmonic analysis.
\end{abstract}

\maketitle{}

%-------------------------------------------------------------------------------
\section{Introduction}

A \emph{lattice polytope} \(P \subset \RR^d\) is the convex hull of finitely many lattice points \(v_1, \dots, v_n \in \ZZ^d\), i.e., \(P = \conv( v_1, \dots, v_n )\).
We will follow the usual convention and denote points contained in the integral lattice \(\ZZ^d\) as \emph{lattice points}.
An important invariant of a lattice polytope \(P \subset \RR^d\) is its \emph{codegree}, the smallest positive integer \(k\) for which \(kP\) has a lattice point in its relative interior:
\[
	\codeg(P) \coloneqq \min \mleft\{ k \in \ZZ_{>0} : \relint(k P) \cap \ZZ^d \neq \emptyset \mright\}.
\]
It is well known that \(1 \le \codeg(P) \le \dim(P) + 1\).
The \emph{degree} of \(P\) is defined as
\[
	\deg(P) \coloneqq \dim(P) + 1 - \codeg(P),
\]
so that \(0 \le \deg(P) \le \dim(P)\).
The name comes from Ehrhart theory: \(\deg(P)\) is the degree of the \(h^*\)-polynomial of \(P\).
We refer to~\cite{BeckRobins2015} for details and further references.

In this work we study a question by Batyrev and Nill from 2006 (see~\cite[Question~1.13]{BatyrevNill2007}), namely whether lattice polytopes of ``small'' degree (or ``large'' codegree) are ``flat''.
By ``flat'' we mean that a full-dimensional lattice polytope $P \subset \RR^d$ has lattice width one, i.e., there exists a non-zero functional \(u \in \Hom(\ZZ^d, \ZZ)\)  such that 
\[
	\max_{x \in P} u(x) - \min_{x \in P} u(x) = 1.
\]
That is \(P\) lies between two rational hyperplanes that have lattice distance one between them.

Such lattice polytopes emerged at the intersection of algebraic geometry and combinatorics in the last quarter of the previous century.
In particular, they appeared  in the work of Danilov and Khovanskii~\cite{Danilov_Khovanskii} in the context of computing geometric invariants of complete intersections.
Moreover, they appeared in elimination theory, namely in the context of the so-called ``Cayley trick'', see~\cite{GKZ1990} (see also~\cite{GKZ1994}) whose authors attributed the underlying elimination-theoretic idea to Cayley's original work~\cite{Cayley1848}.
These polytopes are now known as \emph{Cayley (lattice) polytopes}.
They have a rich combinatorial structure and play a fundamental role in algebraic geometry, triangulations of polytopes, mirror symmetry, etc.\ (see, for instance,~\cite{BatyrevNill2008, batyrev_borisov_dual_cones, GKZ1994, HRS2000, Sturmfels1994}).

The property of lying between two rational hyperplanes at lattice distance one can be recast as the following, more common, definition. 
\begin{definition}
	 Let $k\geq 1$ and $0, e_1, \ldots, e_k$ be the vertices of the $k$-dimensional unimodular simplex $\Delta_k$ in $\RR^k$, with $e_1, \dots, e_k$ standing for the standard basis of $\RR^k$.
	 A lattice polytope $P$ is called \emph{Cayley}  if there exist non-empty lattice polytopes $P_0,\ldots, P_k \subset \RR^{d-k}$ such that 
	 \[
		 P \cong \conv\mleft( P_0 \times \{ 0 \}, P_1 \times \{ e_1 \}, \dots, P_{k} \times \{ e_{k} \} \mright),
	 \]
	 where $\cong$ is the affine unimodular equivalence.  In this case one also writes $P \cong P_0 * \ldots * P_k$. 
\end{definition}

The precise form of this question that we settle here was conjectured by Dickenstein and Nill~\cite[Conjecture~1.2]{DN2010}, sharpening the question of Batyrev and Nill~\cite[Question~1.13]{BatyrevNill2007}.
\begin{conjecture}[Cayley Lattice Polytope Conjecture]\label{conj:cayley-conjecture}
	Let \(P \subset \RR^d\) be a lattice polytope.
	If \(\dim(P) > 2 \deg(P)\), then \(P\) is a Cayley polytope.
\end{conjecture}
The conjectures in~\cite[Conjecture~1.2]{DN2010} and~\cite[Conjecture~2]{DRHNP2013} also predict a bound on the number of Cayley factors.
Higashitani showed that this refined part fails and proposed an alternative bound~\cite[Conjecture~5.4]{Higashitani2019}.
In this paper we prove Conjecture~\ref{conj:cayley-conjecture} and make no claim about the number of Cayley factors yet.
However, we address this question in ongoing work that builds on the ideas presented here.
The results will be included in a revised version of this preprint.

Note that the bound \(\dim(P) > 2\deg(P)\) is sharp: for \(d = 2k\), the twice dilated standard unimodular simplex \(2\Delta_d\) satisfies \(\deg(2\Delta_d) = k\), but it has lattice width two and is therefore not a Cayley polytope.

Despite many efforts, Conjecture~\ref{conj:cayley-conjecture} was previously only known for the following cases to the best of the authors' knowledge\footnote{Two days before posting this preprint to arXiv, we became aware of a recent hexagonmath paper of de Castro~\cite{Castro2026}, which addresses the same question. Our work was carried out independently.}:
\begin{itemize}
\item{}
	for lattice polytopes with \(\deg(P) \le 1\)~\cite{BatyrevNill2007};
\item{}
	for \(\QQ\)-normal smooth lattice polytopes (see~\cite{DDRP2009}) which was later strengthened to smooth lattice polytopes without the \(\QQ\)-normal assumption (see~\cite{DN2010});
\item{}
	for Gorenstein lattice polytopes (see~\cite{HNP2009});
\item{}
	with a weaker bound, namely \(\dim(P) > \frac{{(\deg(P))}^2 + 19 \deg(P) - 4}2\) (see~\cite{HNP2009}).
\end{itemize}

%-------------------------------------------------------------------------------
\subsection{Relation to adjunction theory}
We would like to mention that Conjecture~\ref{conj:cayley-conjecture} is not only of interest within Ehrhart theory and combinatorics but also related to the following adjunction-theoretic question asked first by Beltrametti and Sommese~\cite{BeltramettiSommese1994}.

Roughly speaking, adjunction theory studies polarised algebraic varieties \((X, L)\) where \(X\) is a complete algebraic variety and \(L\) is an ample line bundle  on \(X\).
Then one introduces the \emph{unnormalised spectral value} as
\[
	\mu(L) \coloneqq \sup \mleft\{ t \in \QQ \mid H^0(X, \mathcal{O}_X( n ( K_X + t L) ) ) =  0  \text{ for all } n > 0 \mright\},
\]
where \(K_X\) denotes the canonical divisor on \(X\), and the supremum is taken as a real number.
The authors of~\cite{DRHNP2013}, following~\cite{BeltramettiSommese1994},  formulated a conjecture that a smooth polarised variety of dimension \(d\) with \(\mu(L) > \frac{d+1}{2}\) is a  fibration (see~\cite[Conjecture~1 and Remark~4.10]{DRHNP2013} for precise meaning).

The relationship to Conjecture~\ref{conj:cayley-conjecture} comes from the toric dictionary: the polarised toric variety of a Cayley polytope is birationally fibred in projective spaces; see~\cite[Appendix, Section~5]{HNP2009} and~\cite[Proposition~4.9]{DRHNP2013}.
For a polarised toric variety \((X, L)\) with lattice polytope \(P\) corresponding to the line bundle $L$, we write \(\mu(P) \coloneqq \mu(L)\).
Since \(\mu(P) \le \codeg(P)\)~\cite[Lemma~1.8]{DRHNP2013} and \(\codeg(P)\) is an integer, the Main Theorem~\ref{maintheorem} implies the following statement, which was also proven in~\cite[Corollary~3.7]{DRHNP2013}.

\begin{corollary}
	Let \(P\) be a \(d\)-dimensional lattice polytope.
	If \(d\) is odd and \(\mu(P) > \frac{d + 1}{2}\), or if \(d\) is even and \(\mu(P) > \frac{d + 2}{2}\), then \(P\) is a Cayley polytope.
\end{corollary}

It would be interesting to know whether our methods also prove the following conjecture~\cite[Section~3, before Proposition~3.9]{DRHNP2013}, which improves the bound in even dimensions; \cite[Conjecture~3]{DRHNP2013} is a stronger version that also bounds the dimension of the Cayley factors.

\begin{conjecture}
	If a \(d\)-dimensional lattice polytope \(P\) satisfies \(\mu(P) > \frac{d + 1}{2}\), then \(P\) is a Cayley polytope.
\end{conjecture}

%-------------------------------------------------------------------------------
\subsection{Methodology}
Let us now outline the strategy of our proof of the Cayley Lattice Polytope Conjecture.
It rests on two main ingredients: a translation of lattice polytopes, their degree, and the Cayley Polytope property into the language of finitely generated abelian groups (Sections~\ref{sec:gale-duality-with-torsion} and~\ref{sec:degree-of-gale-duals}), and an estimate obtained by harmonic analysis (Section~\ref{sec:harmonic-analysis-and-character-fibres}).

%-------------------------------------------------------------------------------
\subsubsection*{Gale duality with torsion}
Classical Gale duality relates two configurations of \(n\) vectors spanning real vector spaces of dimensions \(k\) and \(n - k\), respectively, in such a way that each configuration encodes the linear dependences of the other (see, e.g.,~\cite{Ziegler95}).
In Ehrhart theory, however, the ambient lattice plays a central role, and this information is lost when passing to real vector spaces.
For instance, all \(d\)-dimensional simplices have the same classical Gale dual, although their Ehrhart theory varies greatly.
We suggest to resolve this issue by working with the Gale duality with torsion of Borisov, Chen, and Smith~\cite{borisov_and_co_orbifold_chow}, which replaces real vector spaces by finitely generated abelian groups.
In our setting, the Gale dual of the homogenisation \(\Am\) of a point configuration \((p_1, \dots, p_n)\) in \(\ZZ^d\) is a \emph{zero-sum sequence} \(\Am^\vee = (b_1, \dots, b_n)\), i.e., \(b_1 + \cdots + b_n = 0 \in \Gamma\), which generates a finitely generated abelian group \(\G\), possibly with torsion.
We call this group the \emph{Gale dual group} (see Definition~\ref{dfn:gale-duality}). 
For example, for a simplex, \(\G\) is a finite abelian group.
We note that Gale duality with torsion uniquely describes point configurations:
\begin{theorem}[=Theorem~\ref{thm:harmonic-gale-groups-vs-point-configurations}]
	Consider the map that sends a $d$-dimensional point configuration $(p_1,\ldots,p_n)$ in $\ZZ^d$ to the Gale dual $\Am^\vee$ of its homogenisation $\Am=((p_1,1),\ldots,(p_n,1))$.
    This map induces a bijection between the following sets 
    \[
        \left\{
			\substack{
				(p_1,\ldots,p_n)\text{ a full-dimensional}\\
				\text{ point configuration in }\mathbb Z^d
			}
		\right\}\big/\sim_1
		\quad\xlongrightarrow{}\quad
		\left\{
			\substack{
				(b_1,\ldots,b_n)\text{ in a finitely generated}\\
				\text{abelian group }\Gamma,\ 
				\operatorname{rank}\Gamma=n-d-1,\\
				\displaystyle\langle b_1,\ldots,b_n\rangle=\Gamma,\quad
				\displaystyle\sum_{i=1}^n b_i=0
        }
        \right\}\big/\sim_2,
    \]
    where $\sim_1$ denotes the affine unimodular equivalence of labelled point configurations, and $\sim_2$ denotes equivalence under group isomorphisms preserving the labels.
\end{theorem}
Moreover, a point configuration is Cayley if and only if the Gale dual of its homogenisation contains a non-empty proper zero-sum subsequence (Proposition~\ref{prop:cayley-polytope}).

%-------------------------------------------------------------------------------
\subsubsection*{The harmonic group and the degree}

For a lattice simplex \(\Delta\), the lattice points in the fundamental half-open parallelepiped \(\Pi_\Delta\) spanned by its homogenised vertices \((v_i, 1)\) form a finite abelian group \(\Lambda_\Delta\), a classical tool in the study of lattice simplices (see, for instance,~\cite{BH2013, BH2021, Celaya2018, HNT2021, Tsuchiya2018}).
Its elements are the coefficient vectors \(\lambda \in {[0, 1)}^{d+1}\) for which \(\sum_i \lambda_i (v_i, 1)\) is a lattice point, and \(\deg(\Delta)\) is the largest \emph{age} (or height) of elements in $\Lambda_\Delta$, that is $\deg (\Delta) = \max_{\lambda \in \Lambda_\Delta} \sum_i \lambda_i$.

This description makes sense for any point configuration \( (p_1, \dots, p_n)\) in \(\ZZ^d\): the coefficient vectors \(\lambda \in \RR^n\) with \(\sum_i \lambda_i (p_i, 1) \in \ZZ^{d+1}\), taken modulo \(\ZZ^n\), form a compact abelian group isomorphic to \(\TT^{n-d-1}\) times a finite group, where \(\TT = \RR / \ZZ\).
This group, which we call the \emph{harmonic group}, turns out to be the Pontryagin dual \(\widehat{\G}\) of the Gale dual group with torsion $\G$ of the homogenisation of $(p_1,\ldots,p_n)$. 
The age then becomes a function on the characters $\chi \colon \Gamma \to \TT$ in the harmonic group $\widehat{\Gamma}$:
\[
    \age_{\Am^\vee}(\chi) \coloneqq \sum_i \fractional{\chi(b_i)}.
\]
Here, $\fractional{x}$ denotes the fractional part of an element $x \in \TT$, i.e., $\fractional{x}$ is the unique representative in $[0,1)$ for $x \in \TT$.
In Theorem~\ref{thm:degree-of-gale-dual} we show that \[ \deg(P) = \deg(\Am^\vee) - (n - d - 1), \] where \(\deg(\Am^\vee)\) denotes the maximal age over all the characters in the harmonic group, in complete analogy with the simplex case.   

Together with the characterisation of Cayley polytopes, this turns the Cayley Lattice Polytope Conjecture into a statement about zero-sum sequences in a finitely generated abelian group.
Let us call a sequence $\Am^\vee = (b_1, \dots, b_n)$ in a finitely generated group $\Gamma$  a \emph{minimal zero-sum sequence} if $\Am^\vee$ is a zero-sum and for all $\emptyset \neq I \subsetneq \{1, \dots, n\}$ we have $\sum_{i \in I} b_i \neq 0$ in $\Gamma$.
With our preliminary observations it suffices to prove the following statement, which implies the contrapositive of the Cayley Lattice Polytope Conjecture.
\begin{theorem}[=Theorem~\ref{thm:age-bound}]
    Every minimal zero-sum sequence \(\Bm\) of length \(n\) in a finitely generated abelian group of rank \(r\) which generates a subgroup of finite index satisfies
    \[
    	\deg(\Bm) \ge \frac{n + r - 1}{2}.
    \]
\end{theorem} 

\begin{corollary}[=Main Theorem]\label{maintheorem}
	Conjecture~\ref{conj:cayley-conjecture} is true.
\end{corollary}

%-------------------------------------------------------------------------------
\subsubsection*{Harmonic analysis on character fibres}
We prove Theorem~\ref{thm:age-bound} by harmonic analysis on the harmonic group \(\widehat{\G}\), by induction on the rank of the group \(\G\).
Restricting characters to a saturated subgroup of corank one gives a projection of \(\widehat{\G}\) onto the harmonic group of a group of smaller rank whose fibres are circles, and we bound the age separately along these fibres, taking averages over the circle $\TT$, and on the base.
The key to making this induction work is a \emph{phased} version of the age (Definition~\ref{def:phased-age}), while the base case of finite groups follows from the orthonormality of characters.

%-------------------------------------------------------------------------------
\subsection*{Organisation of the paper}
In Section~\ref{sec:gale-duality-with-torsion} we recall Gale duality with torsion, establish the bijection between lattice point configurations and generating zero-sum sequences in finitely generated abelian groups (Theorem~\ref{thm:harmonic-gale-groups-vs-point-configurations}), and characterise Cayley configurations in terms of their Gale duals (Proposition~\ref{prop:cayley-polytope}).
In Section~\ref{sec:degree-of-gale-duals} we introduce the harmonic group, express the degree of a lattice polytope in terms of the ages of characters (Theorem~\ref{thm:degree-of-gale-dual}), and reformulate the Cayley Lattice Polytope Conjecture as the group-theoretic Theorem~\ref{thm:age-bound}.
At the end of that section we 
describe the technical result needed for the proof and prove Theorem~\ref{thm:age-bound}, and hence the Main Theorem~\ref{maintheorem}. 
Section~\ref{sec:harmonic-analysis-and-character-fibres} is devoted to the proof of the above mentioned technical result, namely Theorem~\ref{thm:phased-block-theorem}.

%-------------------------------------------------------------------------------
\subsection*{Use of AI disclosure}
The core ideas of this paper are due to the authors.
In particular, the description of lattice polytopes in terms of Gale dual groups with torsion and  harmonic groups and the use of harmonic analysis to study the Cayley Polytope Conjecture come from the authors.
However, we want to disclose that we used ChatGPT Sol 5.6, Astra 6.x, Claude Fable 5, and Claude Opus 5 to quickly sanity check ideas, generate examples, and bounce ideas back and forth.
Given the number-theoretic nature of this work, this turned out to be a very effective approach to reject incorrect or not helpful approaches and generate data to come up with new ideas.
Furthermore, this manuscript has been written by the authors with only little use of AI.

%-------------------------------------------------------------------------------
\subsection*{Acknowledgment}

The first author would like to thank Benjamin Nill for his constant encouragement and interest in this work.
Without continuous and gentle ``pushing'' to publish these ideas, we would never had discovered what Gale dual groups with torsion and harmonic groups are capable of.
The second author is funded by the Deutsche Forschungsgemeinschaft (DFG, German Research Foundation) – 539867500 as part of the research priority program Combinatorial Synergies.

%-------------------------------------------------------------------------------
\section{Gale duality with torsion}\label{sec:gale-duality-with-torsion}

%-------------------------------------------------------------------------------
\subsection{Gale duality}

Classically, Gale duality identifies two \emph{real} vector configurations in such a way that each encodes the linear relations among the vectors of the other.
See, for example~\cite{Ziegler95} for the theory and use in the context of polytopes.
However, since Ehrhart theory of lattice polytopes relies on an intricate interplay between the polytope and the ambient lattice, we need to consider a refined Gale duality for sequences of  elements in  finitely generated abelian groups, e.g., ambient abelian groups that capture torsion phenomena.
We are going to consider Gale duality with torsion defined by Borisov, Chen, and Smith in~\cite{borisov_and_co_orbifold_chow} to work with Chow rings of toric Deligne--Mumford stacks. 

Let us consider a finitely generated abelian group $N$.
Recall that by the elementary divisor theorem there exists an isomorphism 
\[
    N \cong \ZZ^r \oplus  \mathbb Z/q_1\mathbb Z\oplus\cdots\oplus \mathbb Z/q_t\mathbb Z,
\]
with $ q_1\mid q_2 \mid \dots \mid q_t$.
The integer $r$ is called the \emph{rank} of $N$. 
Let $\Am=(a_1, \dots, a_n)$ be a finite sequence of elements in $N$ (here, the $a_i$ need not be pairwise distinct).
The sequence $\Am$ determines a map $\al$ from an $n$-dimensional lattice $E\cong \ZZ^n$  with a basis $e_1,\ldots, e_n$ to $N$ that sends $e_i$ to $a_i$.  
In particular, we have an exact sequence 
\begin{equation}\label{eq:gale_duality_seq1}
    0 \longrightarrow \ker \al  \longrightarrow E \xlongrightarrow{\alpha} N.
\end{equation} 
For a finitely generated abelian group $X$ let us write $X^* \coloneqq \Hom(X,\ZZ)$ for its dual. 

Let us first recall the definition of Gale duality with torsion from~\cite[Section~2]{borisov_and_co_orbifold_chow}.

\begin{definition}\label{dfn:gale-duality}
    Let $\Am$ and $\al$ be as above. 
    Choose a free resolution $0 \rightarrow F_1 \xrightarrow{Q} F_0 \xrightarrow{\pi} N \rightarrow 0$ and a lift $B\colon E\to F_0$ of $\alpha$ such that we obtain the following commutative diagram
    \[
        \begin{tikzcd}[column sep=large, row sep=large]
            & & E \arrow[d, "B"'] \arrow[dr, "\alpha"] & \\
            0 \arrow[r] & F_1 \arrow[r, "Q"] &
            F_0 \arrow[r, "\pi"] & N \arrow[r] & 0.
        \end{tikzcd}
    \]
    We define the \emph{Gale dual group} of $\alpha$ by
    \[
        \operatorname{DG}(\alpha) \coloneqq \operatorname{coker}\bigl( (B,Q)^*\colon F_0^*\to E^*\oplus F_1^* \bigr),
    \]
    where $(B,Q) \colon E \oplus F_1 \to F_0$ is the morphism that maps $(u,v) \in E \oplus F_1$ to $B(u) + Q(v)$ in $F_0$.
    The \emph{Gale dual map} $\alpha^\vee\colon E^*\to\operatorname{DG}(\alpha)$ is the composition of the inclusion morphism $E^*\hookrightarrow E^*\oplus F_1^*$ and the quotient map $E^* \oplus F_1^* \to \DG(\al)$.
    Up to natural isomorphism, these constructions are independent of the choices of the free resolution of $N$ and the basis of $E$.
    Moreover, there is an exact sequence (see~\cite[Equation~(2.3)]{borisov_and_co_orbifold_chow})
    \begin{equation}\label{eq:gale_duality_seq2}
        \begin{tikzcd}
            N^* \arrow[r, "\alpha^*"] &
            E^* \arrow[r, "\alpha^\vee"] &
            \DG(\al) \arrow[r] &
            \operatorname{Ext}^1_{\mathbb{Z}}(N,\mathbb{Z}) \arrow[r] &
            0.
        \end{tikzcd}
    \end{equation}
    Let $e_1^*,\ldots, e_n^*$ be the basis of $E^*$ dual to $e_1,\ldots, e_n$, then we define the sequence of elements in $\DG(\al)$ 
    \[
        \Am^\vee \coloneqq \left( \al^\vee(e^*_i) ~:~ i =1,\ldots, n \right)  
    \] 
    to be \emph{Gale dual} of $\Am$.
\end{definition}

The following proposition justifies why Gale duality, as defined in Definition~\ref{dfn:gale-duality}, is called a \emph{duality}.  

\begin{proposition}[{\cite[Proposition~2.2]{borisov_and_co_orbifold_chow}}]\label{prop:duality}
    The map $\alpha^{\vee\vee}$ is naturally isomorphic to $\al$ if and only if the group $\coker \al$ is finite.
\end{proposition}

\begin{remark}
    Recall that $\RR$ is a flat $\ZZ$-module, thus, we can tensor the sequences~\eqref{eq:gale_duality_seq1} and~\eqref{eq:gale_duality_seq2} with $\RR$ to get two exact sequences of real vector spaces.
    Moreover, we have $\operatorname{Ext}^1_{\mathbb{Z}}(N,\mathbb{Z}) \otimes_\ZZ \RR =0$.
    Notice that $\coker \al$ being finite is equivalent to the vector configuration induced by $\Am$ in $N \otimes_{\ZZ} \RR$ spanning the space.
    In this case we return to the classical Gale duality between vector configurations in vector spaces.  
\end{remark}

The central setup for our work is as follows.
We start with lattice points  $p_1,\ldots, p_n$ in  a lattice $N' \cong \ZZ^d$, then we consider the homogenised points $(p_i,1) \in N'\oplus \ZZ \eqqcolon N $ and set 
\[
    \Am=\left( (p_1,1),\ldots, (p_n,1) \right).
\]
When $N$ is a lattice, the $\operatorname{Ext}^1_{\mathbb{Z}}(N,\mathbb{Z})$ group vanishes, and the exact sequence~\eqref{eq:gale_duality_seq2} becomes 
\begin{equation}\label{eq:gale_duality_lattice}
    \begin{tikzcd}
        0 \arrow[r] & N^* \arrow[r, "\alpha^*"] &
        E^* \arrow[r, "\alpha^\vee"] &
        \DG(\al) \arrow[r]  &
        0.
    \end{tikzcd}
\end{equation}
In particular, note that in this case $\Am^\vee$ generates the group $\DG(\al)$.

\begin{example}\label{ex:gale-duality}
    Let $S \subset N'_\RR \cong \RR^d$ be the simplex with vertices $0, q_1 v_1, \dots, q_d v_d$ where $v_1, \dots, v_d$ denote a basis of $N'$ and where $q_1, \dots, q_d \in \ZZ_{\ge1}$.
	Consider the map $\alpha \colon E \cong \ZZ^{d+1} \rightarrow N'\oplus \ZZ =N$ induced by the homogenised vertices of $S$.
    It has matrix
     \[
		\begin{pmatrix}
			0      & q_1    &        & 0\\
			\vdots &        & \ddots &  \\
			0      & 0      &        & q_d\\
			1      & 1      & \cdots & 1
		\end{pmatrix}
    \]
    with respect to the bases $e_0, e_1, \dots, e_d$ of $E$ and $(v_1,0),\dots,(v_d,0), (0,1)$ of $N$.
    Then the pair of exact sequences in Definition~\ref{dfn:gale-duality} becomes
	\[
		\begin{tikzcd}
			0 \arrow[r] & 0 \arrow[r] & E
            \arrow[r, "\alpha"] & N,\\  % chktex 18
			0 & \ZZ / q_1 \ZZ \oplus \cdots \oplus \ZZ / q_d \ZZ \arrow[l] & E^* \arrow[l, "\al^\vee"'] & N^* \arrow[l, "\alpha^*"'] & 0 \arrow[l],  % chktex 18
		\end{tikzcd}
	\]
    and the Gale dual of the sequence of the homogenised vertices $\left(  (q_1 v_1,1), \ldots, (q_d v_d, 1), (0,1) \right)$ is given by the following sequence of elements in $\ZZ / q_1 \ZZ \oplus \cdots \oplus \ZZ / q_d \ZZ$
    \[ 
        \Bigl( (1,0,\ldots,0), \ldots, (0,\ldots,0,1), (-1,\ldots,-1) \Bigr).
    \]
\end{example}

For the following theorem, recall the \emph{dimension} of a point configuration \(\Am=(p_1, \dots, p_n)\) in \(N'\): the \emph{dimension} of \(\Am\) is defined to be the dimension of the affine space generated by \(p_1, \dots, p_n\), i.e., \(\operatorname{aff}_{\RR}(p_1, \dots, p_n)\).

\begin{theorem}\label{thm:harmonic-gale-groups-vs-point-configurations}
	Consider the map that sends a $d$-dimensional point configuration $(p_1,\ldots,p_n)$ in $\ZZ^d$ to the Gale dual $\Am^\vee$ of its homogenisation $\Am=((p_1,1),\ldots,(p_n,1))$.
    This map induces a bijection between the following sets 
    \[
        \left\{
			\substack{
				(p_1,\ldots,p_n)\text{ a full-dimensional}\\
				\text{ point configuration in }\mathbb Z^d
			}
		\right\}\big/\sim_1
		\quad\xlongrightarrow{}\quad
		\left\{
			\substack{
				(b_1,\ldots,b_n)\text{ in a finitely generated}\\
				\text{abelian group }\Gamma,\ 
				\operatorname{rank}\Gamma=n-d-1,\\
				\displaystyle\langle b_1,\ldots,b_n\rangle=\Gamma,\quad
				\displaystyle\sum_{i=1}^n b_i=0
        }
        \right\}\big/\sim_2,
    \]
    where $\sim_1$ denotes the affine unimodular equivalence of labelled point configurations, and $\sim_2$ denotes equivalence under group isomorphisms preserving the labels.
    More precisely, two configurations $(b_1,\ldots,b_n)$ in $\Gamma$ and $(b'_1,\ldots,b'_n)$ in $\Gamma'$ are equivalent if there exists a group isomorphism $\varphi\colon \Gamma\to\Gamma'$ such that
    \[
        \varphi(b_i)=b'_i \qquad\text{for all }i=1,\ldots,n.
    \]
\end{theorem}

\begin{proof}
	Let $\alpha$ be the map determined by the homogenisation $\mathcal A$ of a full-dimensional point configuration.
	We consider $\Am$ as the sequence of elements in the lattice $N=\ZZ^{d}\oplus \ZZ$.
	Since $N$ is a lattice,  by~\eqref{eq:gale_duality_seq2}, the elements $\alpha^\vee(e_1^*),\ldots,\alpha^\vee(e_n^*)$ generate $\DG(\alpha)$, and
	\[
		\operatorname{rank}\DG(\alpha)=n-d-1.
	\]
	Moreover, since for $(0,1) \in N^*$  it holds
	\[
		\alpha^*(0,1)=\sum_{i=1}^n e_i^* \quad\text{and}\quad \alpha^\vee\circ\alpha^*=0,
	\]
	we have $\sum_{i=1}^n\alpha^\vee(e_i^*)=0$.

	Conversely, let $(b_1,\ldots,b_n)$ be a sequence of elements of a finitely generated abelian group $\Gamma$ satisfying the conditions of the theorem.
	Consider the map $\beta:E^*\to\Gamma$ sending $e_i^*$ to $b_i$.
	\[
		\begin{tikzcd}[column sep=large, row sep=large]
			& & E^* \arrow[d, "B"'] \arrow[dr, "\beta"] & \\
			0 \arrow[r] & F_1 \arrow[r, "Q"] &
			F_0 \arrow[r, "\pi"] & \G \arrow[r] & 0.
		\end{tikzcd}
	\]
	Since $\beta=\pi\circ B$ is surjective and $\ker\pi=\operatorname{im}Q$, we have $\operatorname{im}B+\operatorname{im}Q=F_0$.
	Thus, $(B,Q)\colon E^*\oplus F_1\to F_0$ is surjective.

	Let $p\colon E^*\oplus F_1\to E^*$ be the projection onto the first factor.
	We show that $p$ restricts to an isomorphism
	\[
		p|_{\ker(B,Q)}:\ker(B,Q)\xrightarrow{\sim}\ker\beta.
	\]
	Suppose that $(e,f)\in\ker(B,Q)$, i.e., $B(e)+Q(f)=0$.
	Applying $\pi$ to this equality gives $\beta(e)=0$, so $p(e,f)=e\in\ker\beta$.
	Conversely, suppose that $\beta(e)=\pi(B(e))=0$.
	Then $B(e)\in\ker\pi=\operatorname{im}Q$.
	Therefore, there exists a unique $f\in F_1$ such that $B(e)=Q(f)$, and so $(e,-f)\in\ker(B,Q)$.
	Hence, the restriction of $p$ to $\ker(B,Q)$ is an isomorphism onto $\ker\beta$.

	Dualising the short exact sequence of lattices $0 \rightarrow \ker(B,Q) \rightarrow E^*\oplus F_1 \rightarrow F_0 \rightarrow 0$, we obtain
	\[
		0\longrightarrow F_0^* \xrightarrow{(B,Q)^*} E\oplus F_1^* \longrightarrow(\ker\beta)^* \longrightarrow 0.
	\]
	Hence, $\operatorname{DG}(\beta)\simeq(\ker\beta)^*$, and $\beta^\vee$ is identified with the restriction map $E\to(\ker\beta)^*$.
	In particular, $\operatorname{DG}(\beta)$ is a lattice of rank $d+1$.

	Since $\sum_{i=1}^n b_i=0$, we have $\sum_{i=1}^n e_i^*\in\ker\beta$.
	Since $\DG(\beta) \simeq (\ker \beta)^*$, we can look at evaluations of $f \in \DG(\beta)$ on elements of $\ker \beta$.
	The evaluation at $\sum_{i=1}^n e_i^*$ defines a homomorphism
	\[
		\lambda\colon \operatorname{DG}(\beta)\to\mathbb Z
	\]
	satisfying $\lambda(\beta^\vee(e_i))=1$ for all
	$i=1,\ldots,n$. In particular, $\lambda$ is surjective.

	Let $N'\coloneqq\ker\lambda$ and $v\coloneqq\beta^\vee(e_1)$.
	Since $\lambda(v)=1$, we have
	\[
		\operatorname{DG}(\beta) =N'\oplus\mathbb Zv\simeq N'\oplus\mathbb Z,
	\]
	where $N'$ is a lattice of rank $d$.
	Under this identification, we have $\beta^\vee(e_i)=(p_i,1)$, where $p_i\coloneqq\beta^\vee(e_i)-v\in N'$.
	Since $\operatorname{coker}\beta^\vee$ is finite, the points $p_1,\ldots,p_n$ form a full-dimensional point configuration in $N'$.
	The choice of a basis of $N'$ determines the point configuration $(p_1,\ldots,p_n)$ in $\mathbb Z^d$ up to unimodular equivalence.

	By Proposition~\ref{prop:duality}, the two constructions are inverse up to the respective equivalence relations, giving the desired bijection.
\end{proof}

%-------------------------------------------------------------------------------
\subsection{Cayley configurations}\label{sec:cayley-configurations}
We call a sequence of elements $(b_1,\ldots,b_n)$ in a finitely generated abelian group $\Gamma$ \emph{zero-sum} if $\sum_{i=1}^n b_i=0$.
So, in particular, the Gale dual of a homogenised point configuration is always a zero-sum sequence. 
\begin{definition}
    We call a point configuration $(p_1,\ldots, p_n)$ in $\ZZ^d$ \emph{Cayley} if its convex hull is a Cayley lattice polytope, i.e., there exists an affine lattice map $\mathbb Z^d\to\mathbb Z$ sending the configuration onto $\{0,1\}$.
\end{definition}
An important motivation for us to study Gale duality with torsion is given by the observation that Cayley configurations can be transparently characterised in terms of their Gale duals.
It was previously known that if the classical Gale dual of a homogenised point configuration can be written as a disjoint union of zero-sum subsets, then there must be a projection to the vertices of a not necessarily unimodular lattice simplex~\cite[Proposition 7.22]{arnau_thesis}. 
Moreover, if one only considers spanning point configurations, i.e., those $(p_1,\ldots, p_n)$ for which $((p_1,1),\ldots,(p_n,1))$ generates $\ZZ^{d+1}$, then the classical Gale duality gives a one-to-one correspondence between Cayley point configurations and point configurations with the corresponding Gale dual containing a proper zero-sum subsequence.  
The notion of Gale duality with torsion extends this correspondence to the non-spanning case. 

\begin{proposition}\label{prop:cayley-polytope}
	A point configuration $\mathcal{P} =(p_1,\ldots,p_n)$ is Cayley if and only if there exists a non-empty proper zero-sum subsequence of the Gale  dual of its homogenisation. 
\end{proposition}
\begin{proof}
	We adapt the proof of Padrol~\cite{arnau_thesis} to our setting.
	Let $\Am$ be the homogenisation of $\mathcal{P}$ in $N=\ZZ^{d+1}$ and $\al$ be the corresponding lattice map $\al\colon E \rightarrow N$.
	Suppose first $\mathcal{P}$ is Cayley, i.e., there exists a lattice map $h \colon \ZZ^{d+1}\rightarrow \ZZ$  sending $\mathcal{A}$ onto $\{0,1\}$.
	Let $I=\{i:h((p_i,1))=1\}$.
	Writing $h(x)=\langle u,x\rangle$ for some $u\in N^*$, we have $ \alpha^*(u)=\sum_{i\in I}e_i^*$.
	Since $\alpha^\vee\circ\alpha^*=0$, we obtain
	\[
		\sum_{i\in I}b_i =\alpha^\vee\left(\sum_{i\in I}e_i^*\right)=0.
	\]

	Conversely, suppose that $\sum_{i\in I}b_i=0$ for some non-empty proper subset $I\subsetneq\{1,\ldots,n\}$.
	By the exactness of~\eqref{eq:gale_duality_seq2}, there exists $u\in N^*$ such that
	\[
		\alpha^*(u)=\sum_{i\in I}e_i^*.
	\]
	In particular, the lattice map $h(x)=\langle u,x\rangle$ satisfies
	\[
		h((p_i,1))=
		\begin{cases}
			1,& i\in I,\\
			0,& i\notin I.
		\end{cases}
	\]
	Thus, $(p_1,\ldots,p_n)$ is Cayley.
\end{proof}

In~\cite[Proposition~5.1]{Higashitani2019}, a similar result was proven for the simplex case.

\begin{example}
	Consider the point configuration  $\left((0,0),(2,0),(0,2),(2,2)\right)$.
	The corresponding map $\al\colon \ZZ^4 \to \ZZ^3$ is given by the matrix
	\[
	\begin{pmatrix}
		0&2&0&2\\
		0&0&2&2\\
		1&1&1&1
	\end{pmatrix}.
	\]
	The sequence~\eqref{eq:gale_duality_seq1} in this case is  
	\[
		0\longrightarrow \mathbb Z \xrightarrow{\ (1,-1,-1,1)^{\mathsf T}\ } \mathbb Z^4 \xrightarrow{\ \al\ } \mathbb Z^3,
	\]
	and the sequence~\eqref{eq:gale_duality_lattice} becomes
	\[
		0\longrightarrow \mathbb Z^3 \xrightarrow{\ \al^{*}\ } \mathbb Z^4 \xrightarrow{\ \al^\vee\ } \mathbb Z\oplus(\mathbb Z/2\mathbb Z)^2 \longrightarrow 0,
	\]
	where
	\[
		\al^\vee(x_1,x_2,x_3,x_4) = \bigl( x_1-x_2-x_3+x_4,\, \overline{x_2-x_1},\, \overline{x_3-x_1} \bigr).
	\]
	Thus, the  Gale dual is a sequence in $\DG(\al)=\mathbb Z\oplus(\mathbb Z/2\mathbb Z)^2$ consisting of the images of the standard basis vectors under $\al^\vee$, that is 
	\[
		\left(
		(1,\bar 1,\bar 1),\,
		(-1,\bar 1,\bar 0),\,
		(-1,\bar 0,\bar 1),\,
		(1,\bar 0,\bar 0)
		\right).
	\]
	One can verify that there is no proper zero-sum subsequence, and thus by our previous proposition the given point configuration is not Cayley.
	Moreover, one can see that looking at the classical Gale dual, that is, the image in $\DG(\al)/\DG(\al)_{tors}$, would not be enough, since it would in fact have proper zero-sum subsequences.
\end{example}

%-------------------------------------------------------------------------------
\section{Degree of Gale duals}\label{sec:degree-of-gale-duals}

Using Gale duality with torsion we have successfully reinterpreted the characterisation of Cayley polytopes in terms of finitely generated abelian groups.
This section is devoted to translating the notion of the degree of a lattice polytope to the language of Gale dual groups with torsion and outlining the proof of the Cayley conjecture stated in terms of Gale duals.
In order to do this, one has to work with the Pontryagin dual of the Gale dual group, which is a natural generalisation of the abelian group of lattice points in the half-open parallelepiped of a lattice  simplex. 

We consider the groups $\DG(\al)$ as  locally compact abelian (LCA) groups. 
We refer the reader to~\cite{Morris77} or~\cite{Rudin1990} as a general reference on LCA groups. 
The \emph{Pontryagin dual} of an LCA group $G$ is defined to be 
\[
	\widehat{G} \coloneqq \{ \chi \colon G \to \TT \text{ continuous homomorphism}\}
\]
where \(\TT \coloneqq \RR/\ZZ\) is the \(1\)-dimensional real torus.
Notice that, by slightly abusing notation, we write $\widehat{\DG}(\al)$ for the Pontryagin dual of $\DG(\al)$.
Finally, recall that \(\widehat{\ZZ^n} \cong \TT^n\) and \(\widehat{\RR^n} \cong \RR^n\) (e.g., see~\cite[Corollaries~1 and 2 to Theorem~13]{Morris77}).

We equip finitely generated abelian groups  with the discrete topology.
Thus,  all the homomorphisms from such a group to  the $1$-dimensional real torus  $\TT$ are continuous.
Since $\TT$ is an injective group, the functor $\Hom(-, \mathbb{T})$  is  exact, thus, applying it to the exact sequence~\eqref{eq:gale_duality_lattice} we get another exact sequence
\begin{equation}\label{eq:pontryagin_dual_sequence}
		\begin{tikzcd}
			0 \arrow[r]& \widehat{\DG}(\al) \arrow[r, "\widehat{\al^\vee}"] & \widehat{E^*} \arrow[r] & \widehat{N^*} \arrow[r] & 0. % chktex 18
		\end{tikzcd}    
\end{equation}
The duals of $E^*$ and $N^*$ are tori of the corresponding dimensions, namely $\widehat{E^*}=E\otimes\TT$ and $\widehat{N^*}=N\otimes\TT$.
The dual map between them in the above sequence  is given by $\al\otimes \id_{\TT}$, thus
\[
    \widehat{\DG}(\al) = \ker \left( \alpha \otimes \id_{\TT}\colon E\otimes\TT \rightarrow N \otimes \TT \right).
\] 
For a lattice $X$ write $X_\RR$ for the vector space $X \otimes \RR$. Under the canonical identifications \(E\otimes\mathbb T\cong E_{\mathbb R}/E\) and \(N\otimes\mathbb T\cong N_{\mathbb R}/N\), the map \(\alpha\otimes \id_{\TT}\) is induced by the map \(\alpha_{\mathbb R}=\al \otimes \id_{\RR}\colon E_{\mathbb R}\to N_{\mathbb R}\).
Consequently, its kernel consists precisely of the classes \(x+E\) such that \(\alpha_{\mathbb R}(x)\in N\). Hence,
\begin{equation}\label{eq:pontryagin_identification}
    \widehat{\DG}(\al) \cong\alpha_{\RR}^{-1}(N)/E.
\end{equation}

\begin{definition}
    We call the Pontryagin dual $\widehat{\DG}(\al)$ of the Gale dual group of $\alpha$ the \emph{harmonic  group} of $\al$. 
\end{definition}

\begin{remark}\label{rem:gale-dual-group-of-simplices}
    When $\{v_1,\ldots,v_{d+1}\}$ is the set of vertices of a lattice simplex $\Delta$, and $\al\colon E\rightarrow \ZZ^{d+1}$ comes from the homogenisation of the vertices, the group $\widehat{\DG}(\al)$  is well known: recall that to a simplex $\Delta$ one associates the half-open parallelepiped 
    \[
        \Pi_{\Delta} = \left\{ \sum_{i=1}^{d+1}\lambda_i (v_i,1) \in N_{\RR} ~:~  0 \leq \lambda_i <1 \right\}.
    \]
    Then the set of $(\lambda_1, \ldots, \lambda_{d+1})$ corresponding to the lattice points of $\Pi_\Delta$ forms an abelian group $\Lambda_\Delta$ under addition modulo $1$.
	If the map $\alpha_{\mathbb{R}} \colon \mathbb{R}^{d+1} \to \mathbb{R}^{d+1}$ has matrix $A$  with respect to the standard basis of $\mathbb{R}^{d+1}$, whose inverse is  $A^{-1}=(a_{ij})_{i,j}$, then one can verify that  $\Lambda_\Delta$ is generated by $\sum_i a_{ij} e_i$, i.e., by the columns of the inverse $A^{-1}$ considered modulo the lattice $E$. 
	This is exactly the harmonic  group $\widehat{\DG}(\al)$ of the simplex. The explicit identification is given by sending the character $\chi \in \widehat{\DG}(\al)$ to the sequence $(\{\chi(b_i)\} ~:~ b_i \in \Am^\vee) \in \Lambda_\Delta$. 
      
    This construction was studied in~\cite{BH2013} and has been used in several classification results for lattice simplices~\cite{BH2021,Celaya2018,HNT2021,Tsuchiya2018,thin_simplices}.
\end{remark}

\begin{example}
    Let $\Am=\{(0,0),(2,0),(0,2)\}$ be the vertices of the twice dilated unimodular simplex $2\Delta_2$ in $\ZZ^2$.
	The inverse matrix of $\al_\RR \colon \RR^3 \to \RR^3$ with respect to the standard basis of $\RR^3$ is 
    \[
		\al_\RR^{-1} = \begin{pmatrix}
			-\frac{1}{2} & -\frac{1}{2} & 1 \\
			\hphantom{-}\frac{1}{2} & \hphantom{-}0 & 0 \\
			\hphantom{-}0 & \hphantom{-}\frac{1}{2} & 0
        \end{pmatrix},
    \] 
    and thus, the corresponding harmonic group is
    \[
        \Lambda_{2 \Delta_2} = \left\{ \left(0,0,0\right),\left(\frac12,0,\frac12\right),\left(\frac12,\frac12,0\right),\left(0,\frac12,\frac12\right)   \right\}\simeq \left(\ZZ/2 \ZZ \right)^2.
    \]
\end{example}

The degree of a simplex can be easily deduced using the half-open parallelepiped $\Pi_\Delta$: it is exactly the biggest value of the last coordinate, also known as age or height, of the points in $\Pi_\Delta \cap N$ (see, e.g.,~\cite[Corollary 3.11]{BeckRobins2015}).
Equivalently, we can use the group $\Lambda_\Delta$ for determining the degree
\[
    \deg \Delta = \max_{ \lambda \in \Lambda_\Delta} \sum_{i=1}^{d+1}{\lambda_i}.
\]

The crucial idea of the first author was that this should extend to the case of general lattice polytopes as well, where the harmonic group $\widehat{\DG}(\al)$ is no longer a finite group, but a more general LCA group.

\begin{definition}
     For $t\in \TT$, we denote by $\{t\}$ its unique representative in $[0,1)$.
     For a real number \(r\), applying this convention to its class in \(\mathbb T=\mathbb R/\mathbb Z\) gives the usual fractional part \(\{r\}=r-\lfloor r\rfloor\).
\end{definition}

\begin{definition} \label{dfn:degree_and_age}
	For a sequence of elements $\Bm$ in a finitely generated abelian group $\G$ and a character $\chi \in \widehat{\G}$ we call 
	\[
		\age_{\Bm}(\chi) \coloneqq \sum_{ b \in \Bm} \{ \chi(b) \}
	\] 
	the \emph{age} of $\chi$ with respect to $\Bm$.

	Recall from Section~\ref{sec:cayley-configurations} the definition of a zero-sum sequence $\Bm$ in a finitely generated abelian group $\Gamma$.
	Then for a finite zero-sum sequence of elements \(\Bm \) in \(\G\), i.e., $ \sum_{b \in \Bm} b =0$, it easily follows that \(\age_{\Bm}(\chi) \in \ZZ_{\ge0}\) for any character $\chi \in \widehat{\G}$.
	Moreover, it follows that \(\age_{\Bm} (\chi)\) can only take the values from $0$ to $|\Bm|-1$.
	Therefore, we may use the maximum instead of the supremum in the following definition of the \emph{degree} of $\Bm$ in $\G$:
	\[
		\deg(\Bm) \coloneqq \max_{\chi \in \widehat{\G}} \age_{\Bm}(\chi).
	\]
\end{definition}

\begin{theorem}\label{thm:degree-of-gale-dual}
	Let $(a_1,\ldots,a_n)$ be a point configuration in $\ZZ^d$, and $\Am$ be its homogenisation in $N=\ZZ^{d+1}$.
	Let $\al\colon E \rightarrow  N$ be the corresponding lattice map defined by $\Am$.
	Then for $P=\conv(a_1,\ldots,a_n)$ we have
	\[
		\deg P = \deg(\Am^\vee) - (n-d-1).
	\] 
\end{theorem}
\begin{proof}
    Let $\Am^\vee=(b_1,\ldots,b_n)$ be the Gale dual sequence of the homogenisation $\Am$. 
    Recall that the codegree of a polytope $P$ is $\codeg(P) \coloneqq \min \mleft\{ k \in \ZZ_{>0} : \relint(k P) \cap \ZZ^d \neq \emptyset \mright\}$.
    We are going to show that 
    \[ 
        \codeg(P) = n - \max_{\chi \in \widehat{\DG}(\al)} \age(\chi).
    \] 
    % \[ \codeg(P) = \min_{\chi \in \widehat{\DG}(\al)} \sum_{i=1}^n\left( 1- \{ \chi(b_i) \} \right). \]
    
    ``$\leq$'': suppose some character $\chi$ has $\age(\chi) =k$.
    Consider a point $\sum_{i=1}^n\{ \chi(b_i) \} (a_i,1) \in N_\RR$.
    Let us show that it is in fact a lattice point, i.e. it belongs to $N$.
    By definition $\widehat{\al^\vee}(\chi) = \chi \circ \al^{\vee}$, since $\chi \circ \al^{\vee}(e_i^*) = \chi(b_i)$, we have 
    \[
        \widehat{\alpha^\vee}(\chi) = \sum_{i=1}^n e_i\otimes\chi(b_i).
    \]
    By exactness of the Pontryagin dual sequence~\eqref{eq:pontryagin_dual_sequence} and the fact that $\al$ is defined by the point configuration $(a_1,\ldots, a_n)$ we have 
    \[
        0 = (\alpha\otimes\operatorname{id}_{\mathbb T}) \left(\sum_{i=1}^n e_i\otimes\chi(b_i)\right) =\sum_{i=1}^n(a_i,1)\otimes\chi(b_i).
    \]
    Under the canonical identification $N\otimes\mathbb T\simeq N_{\mathbb R}/N$, this means precisely that $\sum_{i=1}^n\{\chi(b_i)\}(a_i,1)\in N$.
    Moreover, this implies that the point
    \[
        p=\sum_{i=1}^n \left[1-\{ \chi(b_i)  \} \right](a_i,1)
    \]
    is also in $N$ and has last coordinate $n-k$.
    Since $1-\{\chi(b_i)\}>0$ for all $i$, we have
    \[
        \sum_{i=1}^n (1-\{\chi(b_i)\})a_i \in \operatorname{relint}((n-k)P)\cap\ZZ^d.
    \]
    Hence, $\operatorname{codeg}(P)\leq n-k$. 
    
    ``$\geq$'': Conversely, let $k=\codeg(P)$ and $p \in \operatorname{relint}(k P)$ be a lattice point.
    Since $p/k\in\operatorname{relint}(P)$, we may write
    \[
        (p,k) = \sum_{i=1}^n \lambda_i (a_i,1)
    \]
    for some $0<\lambda_i\leq 1$, otherwise subtracting $a_i$ would lead to a point in the smaller dilation, contradicting the minimality of $k$. 
    Thus, the point $\widetilde p=\sum_{i=1}^n(1-\lambda_i)(a_i,1)$ belongs to $N$, and we have
    \[
        \sum_{i=1}^n(1-\lambda_i)e_i\in\alpha_{\mathbb R}^{-1}(N).
    \]
    Under the identification~\eqref{eq:pontryagin_identification} this defines a character $\chi \in \widehat{\DG}(\alpha)$ with $\{\chi(b_i)\}=1-\lambda_i$ for all $i$.
    Hence, $\age (\chi)=n-k$. 
    Transforming codegree to degree finishes the proof. 
\end{proof}

\begin{remark}
	We would like to remark that although the definition of degree of a point configuration $\Bm$ in a finitely generated group $\Gamma$ as given here works, it may not be the first thing to come to mind.
	Indeed, originally, the authors studied the harmonic group $\widehat{\DG}(\alpha) \cong \alpha^{-1}_\RR(N)/E$, or rather $\alpha^{-1}_\RR(N)$, and found a way to express the degree of a full-dimensional lattice polytope $P \subset \RR^d$ in terms of the harmonic group of its homogenised vertices.
	To be more precise, if $\al^{-1}_\RR(N)$ denotes the preimage of $N$ under the linear map $\alpha_\RR \colon E\otimes\RR \to N\otimes\RR$ induced by the homogenised vertices $((v_1,1), \dots, (v_n,1))$ of $P$, then
	\[
		\deg(P) = \max \mleft\{ \sum_{i=1}^n \{x_i\} : (x_1, \dots, x_n) \in \alpha_\RR^{-1}(N) \mright\} - k
	\]
	where $k$ is the dimension of an inclusion maximal linear subspace contained in $\alpha_\RR^{-1}(N)$ (see 
	~\cite[Section VII.2]{Bourbaki:GenTop} for more details).
	That is, one can also get a description of the degree in terms of $\al_\RR^{-1}(N)$.
	
	The authors then investigated the Cayley Polytope conjecture by studying lattice simplices whose harmonic group $\widehat{\DG}(\al) \cong \al_\RR^{-1}(N)/E$ is a finite abelian group, namely the abelian group $\Lambda_\Delta$.
	For this case, the authors were able to obtain a proof of the Cayley polytope conjecture.
	However, we were unable to extend this approach to the case of lattice polytopes.
	Our idea was to translate the Cayley polytope conjecture into properties of $\al^{-1}_\RR(N)$ (or $\widehat{\DG}(\alpha)$) and its Pontryagin dual which would allow us to use harmonic analysis to study the question.
	Notice that the Pontryagin dual group of $\widehat{\DG}(\alpha)$ is naturally isomorphic to the Gale dual group with torsion  of the homogenised vertices of the polytope.
	This observation eventually led us to refine our definitions which are the ones presented in this paper and which allow us to prove the Cayley polytope conjecture.

	We wanted to mention this as the degree of a lattice polytope and whether it is a Cayley polytope or not, accepts dual descriptions which may look more natural at first glance.
	Unfortunately, the authors were unable to use this approach to develop a rigorous proof.
	Only after considering the Pontryagin dual of the groups, that is, the Gale dual with torsion of the vertices of the polytope, we were able to obtain the desired argument.
 \end{remark}

Now we can reformulate the Cayley conjecture completely in terms of Gale duals, substituting the degree of a lattice polytope by the degree of its  Gale dual, and the property of having width 1 by the property of having a proper zero-sum subsequence in the Gale dual (see Proposition~\ref{prop:cayley-polytope}).
We are going to prove the contrapositive of this statement, formulated more generally for finitely generated abelian groups. 

For the following theorem, recall that a sequence \(\Bm = (b_1, \dots, b_n)\) in a finitely generated abelian group \(\Gamma\) is said to be a \emph{minimal zero-sum} if \(b_1 + \cdots + b_n = 0\) and for all \(\emptyset \neq I \subsetneq \{1, \dots, n\}\) we have \(\sum_{i \in I} b_i \neq 0\) in \(\Gamma\).
Closely related to minimal zero-sum sequences are zero-sum-free sequences.
Let us define a sequence $\Bm = (b_1, \dots, b_q)$ in $\Gamma$ to be \emph{zero-sum-free} if for all $\emptyset \neq I \subseteq \{1, \dots, q\}$, we have that $\sum_{i \in I} b_i \neq 0$ in $\Gamma$.
Clearly, if $\Bm'$ is a proper subsequence of $\Bm$, then $\Bm'$ is zero-sum-free.

\begin{theorem}\label{thm:age-bound}
	Let \(\G\) be a finitely generated abelian group of rank \(r \ge0\).
    Let \(\Bm = (b_1, \dots, b_n)\) be a minimal zero-sum sequence in \(\G\) generating a subgroup of finite index in $\G$.
    Then
	\[
		\deg(\Bm) \ge \frac{n + r - 1}2.
	\]
\end{theorem}

This theorem allows us to complete the proof of the Cayley lattice polytope conjecture~\ref{conj:cayley-conjecture}.
\begin{proof}[Proof of Conjecture~\ref{conj:cayley-conjecture}]
    Let $P = \conv(p_1, \dots, p_n) \subset \RR^d$ be a full-dimensional lattice polytope.
    Typically, one would choose the $p_i$ as the vertices of $P$, but our argument works for any choice of lattice points whose convex hull gives $P$.
    Let $\Am$ be the homogenisation of $(p_1, \dots, p_n)$.
    Then the Gale dual group $\G$ is of rank $r=n-d-1$ and the Gale dual with torsion $\Am^\vee$ is a zero-sum sequence of length $n$.

    Suppose that $P$ is not a Cayley polytope.
    Then by Proposition~\ref{prop:cayley-polytope} the Gale dual $\Am^\vee$ is a minimal zero-sum sequence. 
    Therefore, Theorem~\ref{thm:age-bound} implies that 
    \[
        \deg(P) = \deg(\Am^\vee) - (n-d-1) \ge \frac{n + r - 1}2 - (n-d-1) = \frac{d}{2}.
    \]
\end{proof}

%-------------------------------------------------------------------------------
\subsection{Strategy of the proof}\label{subsec:proof-strategy} 

The machinery used for our proof of Theorem~\ref{thm:age-bound} relies heavily on harmonic analysis on the Pontryagin dual group $\widehat{\G}$. 
The proof  relies on the following key result.

Let $\Bm$ be a zero-sum-free sequence of length $q$ that generates a subgroup of finite index in $\G$. 
In Theorem~\ref{thm:phased-block-theorem} we will show that there is the following bound on the supremum of age 
\begin{equation}\label{eq:phased-block-theorem-age-bound-no-phases}
		\sup_{\varphi \in \widehat{\G}} \age_{\Bm}(\varphi) \ge \frac{q + r}2.
\end{equation}
Note that the sequence $\Bm$ here is zero-sum-free, unlike in Theorem~\ref{thm:age-bound}. However, this is enough for the proof. 

The next argument requires the following notion.
For a subgroup $H \subseteq \G$, its \emph{saturation} in $\G$ is the subgroup
\[ 
    \sat_\G(H) \coloneqq \left\{ x \in \G~:~  m x \in H \text{ for some integer } m\geq 1 \right\}.
\]
If $\sat_\G(H)=H$, then $H$ is called \emph{saturated}.
Please note that like before we will slightly abuse notation and write $\widehat{\sat_\G}(H)$ for the Pontryagin dual of the group $\sat_\G(H)$.

The core idea behind~\eqref{eq:phased-block-theorem-age-bound-no-phases} relies on the following induction. 
Let $W\subseteq \G$ be a saturated subgroup of rank $r-1$. One can estimate the age of a character for some sequence $\Bm$ by 
splitting the computation into two computations over a fibre of $\pi_W$  and over the base $\widehat{W}$. 
Doing this inductively, one reduces to the rank $0$ case, which is usually manageable since $\G$ is then just a finite abelian group.

Moreover, we would like to emphasise here that the crucial piece needed to prove~\eqref{eq:phased-block-theorem-age-bound-no-phases} is the introduction of the phased age, see Definition~\ref{def:phased-age}. 

\begin{proof}[Proof of Theorem~\ref{thm:age-bound}]
	Let $\Bm = (b_1, \dots, b_n)$ be a minimal zero-sum sequence in $\G$ such that it generates a subgroup of finite index in $\G$.
    If $n=1$, then since $\Bm$ is zero-sum, we have $b_1=0$ and since $\Bm$ generates a subgroup of finite index, we have  $\rank \G =0$, so the inequality in question becomes trivial $\deg (\Bm) \geq 0$. 

    For $n\geq2$ consider the subsequence
	\[
		\Bm'\coloneqq (b_1,\ldots,b_{n-1}).
	\]
	Since $\Bm$ is a minimal zero-sum sequence, $\Bm'$
	is zero-sum-free. Moreover, since $\Bm$ is zero-sum, it follows that $\Bm$ and $\Bm'$ generate the same subgroup in $\G$. 
	Applying inequality~\eqref{eq:phased-block-theorem-age-bound-no-phases} we get 
	\[
		\sup_{\varphi \in \widehat{\G}} \age_{\Bm'}(\varphi) \ge \frac{n-1+r}2.
	\]
    Since fractional parts are non-negative, for every character $\varphi \in \widehat{\G}$ we have 
    \[
        \age_\Bm(\varphi) = \age_{\Bm'}(\varphi) + \{ \varphi(b_n)\} \geq \age_{\Bm'}(\varphi).
    \] 
    Taking suprema, we arrive at 
    \[
        \deg( \Bm )\geq \frac{n+r-1}{2}.
    \] 
	This completes the proof of Theorem~\ref{thm:age-bound}.    
\end{proof}

%-------------------------------------------------------------------------------
\section{Harmonic analysis and character fibres}\label{sec:harmonic-analysis-and-character-fibres}

In this section we prove the main ingredient from Section~\ref{subsec:proof-strategy}, the bound~\eqref{eq:phased-block-theorem-age-bound-no-phases}. It is the case $\rho=0$ of Theorem~\ref{thm:phased-block-theorem} at the end of this section.

%-------------------------------------------------------------------------------
\subsection{Saturated subgroups}\label{sec:saturated-subgroups}
Recall from Section~\ref{subsec:proof-strategy}, the notion of a saturated subgroup $H \subseteq \Gamma$.
Let us use $\G_{tors}$ to denote the \emph{torsion submodule} of $\G$.
Clearly, $\sat_\G(H)_{tors}=\G_{tors}$.
Moreover, the quotient $\G/\sat_\G(H)$ is free of rank $r-\rank H$, thus, for the kernel of the restriction map we have 
\[
	\ker\mleft(\widehat{\G}\to\widehat{\sat_\G}(H)\mright)  \cong \TT^{r-\rank H}.
\]

Let us consider a saturated subgroup $W\subseteq \G$ of rank $r-1$.
This gives us a short exact sequence
\[
	0 \to W \to \Gamma \to \ZZ \to 0
\]
of open continuous homomorphisms.
By~\cite[Proposition~36]{Morris77}, we obtain a dual exact sequence
\[
	0 \to \TT \to \widehat{\Gamma} \xrightarrow{\pi_W} \widehat{W} \to 0
\]
where $\pi_W$ is open and continuous and the map $\TT \to \widehat{\Gamma}$ is a homeomorphism of $\TT$ onto its image in $\widehat{\Gamma}$.
To be more precise, this defines us the restriction map 
\[
    \pi_W \colon \widehat{\G} \rightarrow \widehat{W}, \quad \varphi \mapsto \varphi|_W.
\]
The fibres of this map are non-canonically homeomorphic to the one-dimensional real torus $\TT$.
Indeed, the kernel of $\pi_W$ is $\widehat{\G/W} \cong \widehat{\ZZ} = \TT$. Hence, for a character $\eta \in \widehat{W}$  and any $\varphi_0 \in \widehat{\Gamma}$ such that $\varphi_0|_W = \eta$, we have
\[
    \pi_W^{-1}(\eta) = \varphi_0 + \ker(\pi_W) \simeq \mathbb{T}.
\]
In other words, each fibre is just a translation of $\ker(\pi_W)$.

Since the fibres of $\pi_W$ are circles, everything reduces to estimates for sums of fractional parts $\fractional{mt+\theta}$ on $\TT$ (with $m \in \ZZ \setminus \{0\}$ and $\theta \in \TT$), which we collect in the following subsection.

%-------------------------------------------------------------------------------
\subsection{Computations on a circle}

The following lemma is standard in harmonic analysis and can be obtained by direct integration.
It is a special case of the invariance of Haar measure under continuous surjective group endomorphisms.  
\begin{lemma}\label{lem:haar-mean}
	Let \(m \in \ZZ \setminus \{ 0 \}\) and \(\theta \in \TT\).
	Then
	\[
		\int_\TT \fractional{m t + \theta} \dif t = \frac12.
	\]
\end{lemma}

\begin{lemma}\label{lem:shifted-circle-excess}
    Let $m_1,\ldots,m_q\in\ZZ\setminus\{0\}$ and $\theta_1,\ldots,\theta_q\in\TT$.
    Set $M \coloneqq \sum_{i=1}^q m_i$ and $\theta \coloneqq \sum_{i=1}^q\theta_i$. 
    Then we have the following lower bound
    \[
        S\coloneqq \sup_{t\in\TT}\sum_{i=1}^q \fractional{m_it+\theta_i} \geq \frac{q}{2}+
        \begin{cases}
            \frac{1}{2}, & M\neq 0,\\[4pt]
            \fractional{\theta-\frac{q}{2}}, & M=0.
        \end{cases}
    \]
\end{lemma}

\begin{proof}
    Set $h(t) \coloneqq \sum_{i=1}^q\fractional{m_it+\theta_i}$. 
    Since $S - h(t) \geq 0$, Lemma~\ref{lem:haar-mean} implies 
    \[
         S = \int_{\TT}S \, dt \geq \int_{\TT}h(t)\,\dif t=\frac{q}{2}.
    \]
    We distinguish two cases.
    
    \medskip
    \noindent\emph{Case 1: $M\neq 0$.}
    Combining the fact that $S-h(t) \geq 0$ for every $t\in \TT$ and  Lemma~\ref{lem:haar-mean} we get
    \[
        S-\frac q2 = \int_\TT \left( S - h(t) \right) dt  \geq   \int_\TT \left\{ S - h(t) \right\} dt  = 1/2, 
    \]
    where the last equality follows from $\fractional{S-h(t)}=\fractional{S-Mt-\theta}$.
    
    \medskip
    \noindent\emph{Case 2: $M=0$.}
    For every $t\in\TT$, we have $h(t)\equiv\theta\pmod{\ZZ}.$
    Since this congruence is preserved under taking
    the supremum, we obtain
    \[
        S-\frac{q}{2}
        \equiv\theta-\frac{q}{2}\pmod{\ZZ}.
    \]
    Since $S-q/2\geq 0$, the inequality $x\geq\fractional{x}$ for nonnegative real numbers $x$ yields
    \[
        S-\frac{q}{2}
        \geq\fractional{S-\frac{q}{2}}
        =\fractional{\theta-\frac{q}{2}},
    \]
    which completes the proof.
\end{proof}

\begin{remark}\label{rem:shifted-circle-excess}
		Notice that  we cannot replace the supremum by a maximum.
		For example, for \(q = 1\), \(m_1 = 1\), and \(\theta_1 = 0\), the function is \(h(t) = \fractional{t}\).
		Thus,
		\[
			\sup_{t \in \TT} h(t) = 1 = \frac{q+1}2,
		\]
		but \(h(t) <1\) for every \(t \in \TT\). 

        For this reason, Theorem~\ref{thm:phased-block-theorem} is formulated with suprema: for sequences that are not zero-sum.
\end{remark}

%-------------------------------------------------------------------------------
\subsection{Phased ages on the fibres}
As we already mentioned in Subsection~\ref{subsec:proof-strategy}, the proofs in this section need a version of the age in which each term may be shifted by $\frac12$.
Although shifts by $\frac12$ or $0$ suffice for our purposes, we introduce phased age functions in greater generality, as they may be of independent interest.
\begin{definition}\label{def:phased-age}
	Let \(\Bm = ( b_1, \dots, b_q )\) be a sequence in a finitely generated abelian group \(\G\), and let \(\rho = ( \rho_1, \dots, \rho_q )\) with \(\rho_i \in  \TT\).
	The \emph{phased age} of \(( \Bm, \rho )\) is defined as
	\[
		\age_{\Bm,\rho}(\varphi) \coloneqq \sum_{i=1}^q \fractional{\varphi(b_i) - \rho_i}.
	\]
	Notice that we obtain the ordinary age for \(\rho_i = 0\) for every \(i = 1, \dots, q\). 

    Moreover, we can consider the phased age as a function 
    \[
    	\age_{\Bm,\rho} \colon \widehat{\G} \rightarrow \RR
    \] 
    that sends a character $\varphi \in \widehat{\G}$ to $\age_{\Bm,\rho}(\varphi)$.
\end{definition}

We now study phased ages along the fibres of the restriction map $\pi_W$.
But first let us setup the following notation. 
Let $\Bm=(b_1, \ldots, b_q)$ be an (arbitrary) sequence in $\G$ and let $W \subseteq \G$ be a  subgroup.
We define the following sets of indices 
\begin{equation} \label{eq:labels}
	J \coloneqq \{j\in \{ 1, \dots, q \} ~:~b_j\in W\}, \qquad I \coloneqq \{1, \dots, q \}\setminus J.
\end{equation}
Furthermore, for any sequence $X=(x_1,\ldots,x_q)$ and a subset of indices $J \subseteq \{1, \dots, q\}$ let us denote by $X_J = ( x_i ~:~ i \in J )$ the corresponding subsequence.

\begin{lemma}\label{lem:phased-age-fibre}
	Let $\G$ be a finitely generated abelian group of rank $r\geq 1$, and let $W\subseteq\G$ be a saturated subgroup of rank $r-1$.
	Let $\Bm=(b_1,\ldots,b_n)$ be a sequence in $\G$ and let $\rho=(\rho_1,\ldots,\rho_n)$ with $\rho_i\in\frac{1}{2}\ZZ/\ZZ$ be a sequence of phases.
    Define $b_* \coloneqq \sum_{i\in I}b_i$ and $\rho_* \coloneqq \sum_{i\in I}\rho_i+\frac{|I|}{2}$.
	Then, for every $\eta\in\widehat W$, we have that
    \[
        \sup_{\substack{\varphi \in \pi_W^{-1} (\eta)}}\age_{\Bm,\rho}(\varphi) \geq \age_{\Bm_J,\rho_J}(\eta)+\frac{|I|}{2} +
        \begin{cases}
            \frac{1}{2}, & b_*\notin W, \\[4pt]
            \fractional{\eta(b_*)-\rho_*}, & b_*\in W.
        \end{cases}
	  \]
\end{lemma}

\begin{proof}
	We can  choose a splitting $\G=W \oplus \ZZ u$ for some $u \in \G$.
	Thus, for each $i \in \{1, \dots, n\}$ we can write 
	\[
		b_i = w_i + m_i u
	\]
	for some $w_i \in W$ and $m_i \in \ZZ$.
	Note that $m_i$ being zero or not determines if $b_i$ belongs to $\Bm_J$ or $\Bm_I$. 

	Fix a character $\eta \in \widehat{W}$.
	The splitting $\G = W \oplus \ZZ u$ induces a homeomorphism
	\[
		\TT \longrightarrow \pi_W^{-1}(\eta), \qquad t \longmapsto \varphi_t,
	\]
	where $\varphi_t \in \widehat{\G}$ is defined by
	\[
		\varphi_t(w+mu) \coloneqq \eta(w)+mt \qquad \text{for} \; w + mu \in W \oplus \ZZ u.
	\]
	(Please note that $\varphi_0$ here is not necessarily equal to the choice of $\varphi_0$ at the beginning of the section. Indeed, any choice of $\varphi_t$ for $t \in \TT$ could be taken for $\varphi_0$ there.)
 
	The terms indexed by $J$ are constant along the fibre.
	Hence,
	\[
		\age_{\Bm,\rho}(\varphi_t) =\age_{\Bm_J,\rho_J}(\eta) +\sum_{i\in I}\fractional{m_it+\eta(w_i)-\rho_i}.
	\]
	Setting
	\[
		S\coloneqq\sup_{t\in\TT}\sum_{i\in I} \fractional{m_it+\eta(w_i)-\rho_i},
	\]
	we obtain
	\begin{equation}\label{eq:phased-age-decomposition}
		\sup_{\varphi \in \pi_W^{-1}(\eta)}\age_{\Bm,\rho}(\varphi) =\age_{\Bm_J,\rho_J}(\eta)+S.
	\end{equation}
	Let us bound $S$ using Lemma~\ref{lem:shifted-circle-excess}.
	Since
	\[
		b_*= \sum_{i\in I}w_i+ \left(\sum_{i\in I}m_i\right)u,
	\]
	the condition $b_*\in W$ is equivalent to $\sum_{i\in I}m_i=0$.
	Moreover, in this case $b_*=\sum_{i\in I}w_i$, and hence
	\[
		\sum_{i\in I}\bigl(\eta(w_i)-\rho_i\bigr) -\frac{|I|}{2} =\eta(b_*)-\rho_*.
	\]
	Thus, applying Lemma~\ref{lem:shifted-circle-excess} with $\theta_i=\eta(w_i)-\rho_i$ for $i\in I$, we obtain
	\[
		S\geq\frac{|I|}{2}+
		\begin{cases}
			\frac{1}{2}, & b_*\notin W,\\[4pt]
			\fractional{\eta(b_*)-\rho_*}, & b_*\in W.
		\end{cases}
	\]
	Together with~\eqref{eq:phased-age-decomposition}, this completes the proof.
\end{proof}

%-------------------------------------------------------------------------------
\subsection{Bounding the phased degree}

We are going to prove a generalisation of the bound~\eqref{eq:phased-block-theorem-age-bound-no-phases} to the phased scenario by using induction on the rank of $\Gamma$ and reducing it to the case of finite abelian groups.
The following lemma allows us to handle the finite-group setting.
\begin{lemma}\label{lem:finite-group-avoidance}
	Let \(F\) be a finite abelian group. 
	Let \(\Bm = ( b_1, \dots, b_q )\) be a zero-sum-free sequence in \(F\), and let \(\varepsilon_1, \dots, \varepsilon_q \in \CC^\times\).
	Then there exists a character \(\psi \in \widehat{F}\) such that
	\[
		1 - \varepsilon_j e^{2 \pi i \psi(b_j)} \neq 0 \qquad \text{for all \(j = 1, \dots, q\).}
	\]
\end{lemma}
\begin{proof}
    Since the exponential map $\mathbb R/\mathbb Z\to\mathbb S^1$ is an isomorphism of topological groups, the maps $F \to \mathbb{S}^1; b\mapsto e^{2\pi i\psi(b)}$, for $\psi\in\widehat F$, are precisely the multiplicative characters of $F$.
    Thus, by orthogonality of characters and the fact that $\Bm$ is zero-sum free, the following average does not vanish
	\begin{align*}
		\frac{1}{|F|}\sum_{\psi\in\widehat{F}} \prod_{j=1}^q \left(1-\varepsilon_j e^{2\pi i\psi(b_j)}\right)  &= \frac1{|F|} \sum_{\psi \in \widehat{F}}\sum_{I \subseteq \{1, \dots, q\}} (-1)^{|I|} \mleft( \prod_{j \in I} \varepsilon_j e^{2 \pi i \psi(b_j)} \mright) \\ %\cdot \mleft( \sum_{j \in I} b_j \mright)\\
		&= \sum_{I \subseteq \{ 1, \dots, q \}} (-1)^{|I|} \mleft( \prod_{j \in I} \varepsilon_j \mright) \cdot \mleft(\frac1{|F|} \sum_{\psi \in \widehat{F}} e^{2 \pi i \psi(\sum_{j \in I} b_j)} \mright)\\
		&\stackrel{(*)}{=} \sum_{\substack{I\subseteq\{1, \dots, q\}\\ \sum_{j\in I}b_j=0}} (-1)^{|I|}\prod_{j\in I}\varepsilon_j\\
		&=1
	\end{align*}
	where equation $(*)$ follows from the orthonormality of characters:
	\[
		\frac1{|F|}\sum_{\psi \in \widehat{F}} e^{2 \pi i \psi(c)} = \begin{cases}
			1 & \text{if} \; c=0\\
			0 & \text{otherwise}.
		\end{cases}
	\]
	The last equality above follows from the zero-sum-freeness of $\Bm = (b_1, \dots, b_q)$, i.e., no non-empty subset $I \subseteq \{1, \dots, q\}$ satisfies $\sum_{j \in I} b_j = 0$.
    Thus, there exists $\psi\in\widehat F$ such that $\prod_{j=1}^q \left(1-\varepsilon_j e^{2\pi i\psi(b_j)}\right) \ne 0$.
\end{proof}

In order to formulate Theorem~\ref{thm:phased-block-theorem} we will need the following notion.
\begin{definition}
	Consider the restriction map \(\widehat{\G} \to \widehat{\G}_{tors}\).
	For a character \(\psi \in \widehat{\G}_{tors}\) define the \emph{phased degree on the fibre over \(\psi\)} by
	\[
		\deg_{\G, \psi} (\Bm,\rho) \coloneqq \sup_{\substack{\varphi \in \widehat{\G}\\\varphi|_{\G_{tors}} = \psi}} \age_{\Bm, \rho}(\varphi).
	\]
	Note that if one takes all the phases to be zero and maximises over all the torsion characters $\psi$, then one arrives at the ordinary degree from Definition~\ref{dfn:degree_and_age}. 
\end{definition}

\begin{theorem}\label{thm:phased-block-theorem}
	Let \(\Bm = ( b_1, \dots, b_q )\) be a zero-sum-free sequence generating a subgroup of finite index in \(\G\). 
	Let \(\rho = ( \rho_1, \dots, \rho_q )\) be a sequence in \(\frac12 \ZZ / \ZZ\).
	Then there exists \(\psi \in \widehat{\G_{tors}}\) such that
	\begin{equation}\label{eq:phased-block-theorem-Sigma-N-psi-bound}
		\deg_{\G, \psi}(\Bm, \rho) + \deg_{\G, -\psi}(\Bm, \rho) \ge q + r.
	\end{equation}
	In particular, 
	\begin{equation}\label{eq:phased-block-theorem-age-bound}
		\sup_{\varphi \in \widehat{\G}} \age_{\Bm, \rho}(\varphi) \ge \frac{q + r}2.
	\end{equation}
\end{theorem}
\begin{proof}
	We proceed by induction on $r$.
	The assertion is understood to be quantified over all lengths $q\geq 0$.

	\medskip
	\noindent\emph{Base case $r=0$.}
	Then $\G=\G_{tors}$ is a finite abelian group.
	If $q=0$, both sides of~\eqref{eq:phased-block-theorem-Sigma-N-psi-bound} are zero, so the assertion is clear.
	Suppose that $q\geq 1$.
	By Lemma~\ref{lem:finite-group-avoidance}, applied with $\varepsilon_i=e^{-2\pi i\rho_i}$, there exists a character $\psi\in\widehat{\G_{tors}}$ such that
	\[
		1-e^{2\pi i(\psi(b_i)-\rho_i)} \neq 0 \qquad \text{for all } i \in \{1, \dots, q\}.
	\]
	In particular, $\psi(b_i)-\rho_i\neq 0$ in $\TT$ for every $i \in \{1, \dots, q\}$.
	Note that $2\rho_i=0$ in $\TT$, then since the identity $\fractional{x}+\fractional{-x}=1$ holds for every non-zero $x\in\TT \setminus \{0\}$, we obtain
	\[
		\fractional{\psi(b_i)-\rho_i} +\fractional{-\psi(b_i)-\rho_i}=1
	\]
	for every $i \in \{1, \dots, q\}$.
	As $\G=\G_{tors}$, the supremum collapses and we get 
	\[
		\deg_{\G,\psi}(\Bm,\rho) +\deg_{\G,-\psi}(\Bm,\rho) = \age_{\Bm,\rho}(\psi)+\age_{\Bm,\rho}(-\psi) = \sum_{i=1}^q
		\left( \fractional{\psi(b_i)-\rho_i}
			+\fractional{-\psi(b_i)-\rho_i}
		\right)
		=q.
	\] 
	This proves~\eqref{eq:phased-block-theorem-Sigma-N-psi-bound} for $r=0$.

	\medskip
	\noindent\emph{Induction step.}
	Suppose that $r\geq 1$ and that the assertion holds for finitely generated abelian groups of rank $r-1$ and any $q$. 

	Since $\Bm$ generates a subgroup of finite index in $\G$, after reordering $\Bm$ we may assume that $b_1,\ldots,b_r$ are $\ZZ$-linearly independent.
	Consider the saturated subgroup
	\[
		W \coloneqq \sat_\G\langle b_1,\ldots,b_{r-1}\rangle.
	\]
	Consider again the sets of indices $J$ and $I$ from~\eqref{eq:labels}.
	Since $b_r\notin W$, the set $I$ is non-empty.

	Define a phased sequence $(\Bm',\rho')$ in $W$ by
	\[
		(\Bm',\rho')\coloneqq
		\begin{cases}
			(\Bm_J,\rho_J),
				& b_*\notin W,\\[4pt]
			\left(\Bm_J \cup (b_*),\rho_J \cup (\rho_*)\right),
				& b_*\in W 
		\end{cases},
	\]
	Here $b_*$ and $\rho_*$ are the same as in Lemma~\ref{lem:phased-age-fibre} and  $\Bm_J \cup (b_*)$ denotes the sequence obtained by appending $b_*$ to $\Bm_J$.
	Let $q'$ denote the length of $\Bm'$, so
	\[
		q'=
		\begin{cases}
			|J|,   & b_*\notin W,\\
			|J|+1, & b_*\in W.
		\end{cases}
	\]

	Note that $(\Bm',\rho')$ satisfies the assumptions of the induction hypothesis.
	The sequence $\Bm'$ generates a subgroup of finite index in $W$ and moreover $\Bm'$ is a zero-sum-free sequence since any non-empty zero-sum subsequence of \(\mathcal B'\) would give one of \(\mathcal B\) by replacing the appended term \(b_*\), if present in the subsequence, by the terms \((b_i)_{i\in I}\). 
	We can thus apply the induction hypothesis to $(\Bm',\rho')$ in $W$.
	Since $W_{tors}=\G_{tors}$, there exists a character $\psi\in\widehat{\G_{tors}}$ such that
	\begin{equation}\label{eq:phased-block-induction-hypothesis}
		\deg_{W,\psi}(\Bm',\rho') +\deg_{W,-\psi}(\Bm',\rho') \geq q'+r-1.
	\end{equation}
	Let us now compare the phased degrees of $(\Bm,\rho)$ and $(\Bm',\rho')$.
	Using Lemma~\ref{lem:phased-age-fibre} we get that
	\begin{equation}\label{eq:phased-age-descent}
		\sup_{\varphi \in \pi_W^{-1}(\eta)}\age_{\Bm,\rho}(\varphi) \geq \age_{\Bm',\rho'}(\eta)+\frac{q-q'+1}{2}
	\end{equation}
	for every $\eta\in\widehat W$ independently of $b_*$ being in $W$.
	Here, $\pi_W \colon \widehat{\Gamma} \to \widehat{W}$ denotes the restriction map from Section~\ref{sec:saturated-subgroups}.

	Fix now a character $\chi\in\widehat{\G_{tors}}$.
	Since the fibres of the restriction morphism $\widehat{\G} \rightarrow \widehat{\G_{tors}}$ partition \(\widehat \G\), taking the supremum of a bounded function over \(\widehat \G\) is equivalent to first taking the supremum on each fibre and then over $\widehat{\G_{tors}}$. 
	Since  $W_{tors}=\G_{tors}$, we get 
	\[
		\deg_{\G,\chi}(\Bm,\rho)=\sup_{\substack{\varphi \in \widehat{\G}\\\varphi|_{\G_{tors}} = \chi}} \age_{\Bm, \rho}(\varphi) = \sup_{\substack{\eta \in \widehat{W}\\\eta|_{W_{tors}} = \chi}} \mleft( \sup_{\varphi \in \pi_W^{-1}(\eta)} \age_{\Bm,\rho}(\varphi) \mright).
	\] 
	Using~\eqref{eq:phased-age-descent}, we obtain
	\[ 
		\deg_{\G,\chi}(\Bm,\rho)\geq
		\sup_{\substack{\eta\in\widehat W \\
						 \eta|_{W_{tors}}=\chi}}
			\mleft(
				\age_{\Bm',\rho'}(\eta)
				+\frac{q-q'+1}{2}
			\mright)=
		\deg_{W,\chi}(\Bm',\rho')
		+\frac{q-q'+1}{2}.
	\] 
	Applying this inequality to $\chi=\psi$ and $\chi=-\psi$, and using~\eqref{eq:phased-block-induction-hypothesis}, we obtain the main inequality of the theorem
	\[
		\deg_{\G,\psi}(\Bm,\rho) +\deg_{\G,-\psi}(\Bm,\rho) \geq \deg_{W,\psi}(\Bm', \rho') + \deg_{W,-\psi}(\Bm', \rho') + q - q' + 1 \ge q+r.
	\] 
	Finally, since
	\[
		\deg_{\G,\chi}(\Bm,\rho) \leq \sup_{\varphi\in\widehat{\G}} \age_{\Bm,\rho}(\varphi)
	\]
	for every $\chi\in\widehat{\G_{tors}}$, we have
	\[
		2\sup_{\varphi\in\widehat{\G}} \age_{\Bm,\rho}(\varphi)\geq  q+r.
	\] 
\end{proof}

%-------------------------------------------------------------------------------
\bibliographystyle{plain}
\bibliography{ref}

\end{document}